\documentclass[11pt,reqno]{amsart}
\usepackage{amsmath,amssymb,amsfonts,amsthm,mathtools}
\usepackage{enumitem}
\usepackage{hyperref}
\usepackage{geometry}
\usepackage{lmodern}
\usepackage{microtype}
\usepackage{cite}
\newtheorem{theorem}{Theorem}[section]

\newtheorem{corollary}[theorem]{Corollary}

\theoremstyle{definition}

\newcommand{\D}{\mathbb D}
\newcommand{\C}{\mathbb C}

\newcommand{\T}{\mathbb T}
\newcommand{\dd}{\,d}
\newcommand{\ph}{\varphi}
\newcommand{\K}{\mathcal K}
\title[Carleson-square tests for Shimorin's formulation]{Carleson-Square Tests for Shimorin's Formulation of Brennan's Conjecture}
\author{Sanjay Kumar}
\address{Department of Mathematics, Central University of Jammu, Jammu, India}
\email{sanjay.math@cujammu.ac.in, sanjaykmath@gmail.com}
\date{\today}
\subjclass[2020]{Primary 47B33. Secondary 30C35, 30H20}
\keywords{Brennan's conjecture, weighted composition operators, Bergman spaces, Carleson measures, integral means, endpoint asymptotics}
\begin{document}
\begin{abstract}
Shimorin characterized Brennan's conjecture by the boundedness on
$A^2(\mathbb D)$ of the operators
$W_{\varphi,b}f=(\varphi')^b(f\circ\varphi)$ for every univalent
self-map $\varphi$ of $\mathbb D$ and every $-1<b<0$.
We give a proof of this equivalence using Carleson squares.
The forward implication uses Bertilsson's integral-means theorem.
The Bergman embedding theorem and H\"older's inequality then show
that it suffices to test boundedness along any fixed sequence
$b_n\downarrow-1$ in $(-1,0)$.
For symbols that extend holomorphically across the closed disk
and whose boundary critical points are simple and map into
$\mathbb D$, we also determine the operator-norm limit of the
rescaled operators $(1+b)W_{\varphi,b}^{*}W_{\varphi,b}$ as $b\downarrow-1$.
The limit is a finite sum of rank-one operators formed from the
Bergman kernels at the images of the boundary critical points.
\end{abstract}
\maketitle
\section{Introduction}

Let $\D=\{z\in\C:|z|<1\}$ and $\T=\partial\D$. We use normalized
area measure $dA(z)=dx\,dy/\pi$ on the plane and normalized arc
measure $dm(e^{i\theta})=d\theta/(2\pi)$ on $\T$. Let $\Omega$ be
a simply connected proper plane domain and let $\psi:\Omega\to\D$
be a conformal bijection. Brennan \cite{Brennan} asked whether
\[
   \int_\Omega |\psi'(w)|^p\,dA(w)<\infty
   \qquad\text{for every } \frac43<p<4.
\]
The exponent $p=2$ follows immediately from the area formula,
since $\int_\Omega|\psi'(w)|^2\,dA(w)=A(\D)=1$. For other
exponents it is useful to write $g=\psi^{-1}$. The identities
$\psi'(g(z))g'(z)=1$ and $J_g(z)=|g'(z)|^2$ give
\[
   \int_\Omega |\psi'(w)|^p\,dA(w)
   =\int_\D |g'(z)|^{2-p}\,dA(z).
\]
Thus the range $2<p<4$ corresponds to the negative powers
$2b=2-p$, with $-1<b<0$. The image $g(\D)=\Omega$ may be
unbounded. The passage from this integral identity to an
operator criterion involving only disk self-maps is the content
of Shimorin's formulation \cite{Shimorin}.

Write $A^2(\D)$ for the Bergman space of holomorphic functions
$f$ on $\D$ with
\[
   \|f\|_2^2=\int_\D |f(z)|^2\,dA(z)<\infty.
\]
For a univalent holomorphic self-map $\ph$ of $\D$ and a real
number $b$, consider the weighted composition operator
\[
   W_{\ph,b}f(z)=(\ph'(z))^b f(\ph(z)).
\]
To define the weight, choose a holomorphic logarithm $L$ of
$\ph'$ on $\D$ and put $(\ph')^b=\exp(bL)$. Such a logarithm
exists because $\ph'$ has no zeros and $\D$ is simply connected.
Replacing $L$ by $L+2\pi i k$, $k\in\mathbb Z$, multiplies the
operator by $e^{2\pi i k b}$ and hence leaves its norm unchanged.
At $b=0$ one recovers the ordinary composition operator. For
$b<0$, regions where $|\ph'|$ is small receive greater weight.
Their contribution to the norm also depends on their images
under $\ph$, since the integrand contains $|f(\ph(z))|^2$.

We use the following form of Shimorin's characterization
\cite{Shimorin}.

\begin{theorem}\label{main}
The following assertions are equivalent.
\begin{enumerate}[label=\textup{(\roman*)}]
\item For every simply connected proper plane domain $\Omega$,
      every conformal bijection $\psi:\Omega\to\D$, and every
      $4/3<p<4$,
      \[
         \int_\Omega |\psi'(w)|^p\,dA(w)<\infty.
      \]
\item For every univalent holomorphic self-map $\ph$ of $\D$ and
      every $-1<b<0$, the operator $W_{\ph,b}$ is bounded on
      $A^2(\D)$. Equivalently, there is a finite constant
      $C_{\ph,b}$ such that
      \begin{equation}\label{ineq}
         \int_\D |\ph'(z)|^{2b}|f(\ph(z))|^2\,dA(z)
         \le C_{\ph,b}\|f\|_2^2
         \qquad \bigl(f\in A^2(\D)\bigr).
      \end{equation}
\end{enumerate}
\end{theorem}

The least admissible constant in \eqref{ineq} is
$\|W_{\ph,b}\|^2$. Its dependence on the symbol is already
visible for the dilations $\ph_r(z)=rz$, $0<r<1$. Since
$\|1\|_2=1$,
\[
   \|W_{\ph_r,b}\|\ge \|W_{\ph_r,b}1\|_2=r^b.
\]
For each fixed $b<0$, this lower bound tends to infinity as
$r\downarrow0$. Thus even within the class of dilations,
a common bound for all symbols is impossible.

The proof of Theorem~\ref{main} draws on the relation between
Brennan's problem and the universal integral-means spectrum
studied by Carleson and Makarov \cite{CM}. Hedenmalm and
Shimorin \cite{HS} obtained estimates for this spectrum using
weighted Bergman spaces. In the forward implication below,
we use Bertilsson's integral-means estimate \cite{Bert} in the
form employed by Shimorin \cite{Shimorin}. We apply it on
individual Carleson squares. More precisely, for a Borel set
$E\subset\D$, define
\[
   \mu_{\ph,b}(E)
   =\int_{\ph^{-1}(E)}|\ph'(z)|^{2b}\,dA(z).
\]
By the definition of this measure, the left-hand side of
\eqref{ineq} equals $\int_\D |f(w)|^2\,d\mu_{\ph,b}(w)$.
The Bergman Carleson embedding theorem \cite{Hastings,DS}
therefore reduces boundedness to estimates of the form
\[
   \mu_{\ph,b}(S(I))\le M_{\ph,b}|I|^2,
\]
where $I$ ranges over arcs of $\T$, $|I|=m(I)$, and $S(I)$ is
the Carleson square based on $I$. Testing \eqref{ineq} on $f=1$
gives only the total mass $\mu_{\ph,b}(\D)$. The square estimates
also control how that mass is distributed near the boundary.

A related characterization due to Smith
\cite[Theorem~1.1]{Smith} fixes a conformal map $\tau$ on $\D$
and asks whether there exists an analytic self-map $\sigma$ for
which the weighted composition operator with weight
\[
   \left(\frac{\tau'\circ\sigma}{\tau'}\right)^s
\]
is compact on $A^2(\D)$. In Theorem~\ref{main}, the weight is a
power of the derivative of the symbol itself, and boundedness is
required for every univalent symbol. We use standard facts about
univalent functions from \cite{Duren} and Littlewood's
subordination principle as presented in \cite{Cowen}.

The paper draws two consequences from this analysis. First, one
may fix any sequence $b_n\downarrow-1$ in $(-1,0)$ and test
boundedness only at these exponents. The same sequence works for
every symbol. The deduction uses H\"older's inequality and the
Bergman embedding criterion, and allows the bounds to depend on
both $\ph$ and $n$.

Second, we fix the symbol and determine the leading behavior at
the endpoint. Suppose that $\ph$ extends holomorphically to a
neighborhood of $\overline{\D}$ and that every boundary zero of
$\ph'$ is simple and has image in $\D$. Theorem~\ref{limit}
identifies the operator-norm limit of
\[
   (1+b)W_{\ph,b}^{*}W_{\ph,b}
   \qquad\text{as }b\downarrow-1.
\]
The limit is a finite sum of rank-one operators associated with
the Bergman kernels at the images of the boundary critical points.
When at least one such point is present, the formula gives the
leading constant in the growth of $\|W_{\ph,b}\|$.

The logical role of the recent proofs of Brennan's conjecture
is separate. OpenAI \cite{OAI} gave a proof of the
area-integrability assertion, and Binder, Ivrii, Prause and
Smirnov \cite{BIPS} subsequently gave a shorter argument.
We invoke that conclusion after establishing
Theorem~\ref{main}, to deduce boundedness for the full family
of operators in \eqref{ineq}.

\section{The inverse map and sharpness of the exponent range}

Let $\psi:\Omega\to\D$ be a conformal bijection and set
$g=\psi^{-1}$. Differentiating $\psi(g(z))=z$ gives
$\psi'(g(z))g'(z)=1$. Since the real Jacobian of $g$ is
$|g'(z)|^2$, the change-of-variables formula yields
\begin{align}
 \int_\Omega |\psi'(w)|^p\,dA(w)
 &=\int_\D |\psi'(g(z))|^p |g'(z)|^2\,dA(z) \notag\\
 &=\int_\D |g'(z)|^{2-p}\,dA(z).
 \label{cov}
\end{align}
Both integrands are nonnegative, so \eqref{cov} holds as an
identity in $[0,\infty]$ without any prior integrability
assumption.

Put $b=1-p/2$. Since $g'$ has no zeros in $\D$, we may define
$(g')^b$ using a holomorphic logarithm of $g'$. For real $b$,
the modulus of this function equals $|g'|^b$ for every choice
of logarithm. Consequently,
\[
 \int_\Omega |\psi'(w)|^p\,dA(w)<\infty
 \quad\Longleftrightarrow\quad
 (g')^b\in A^2(\D).
\]
The interval $2<p<4$ corresponds to $-1<b<0$. The classical
integrability results recalled in \cite{Smith} already cover
$4/3<p<3$, including the entire part $4/3<p\leq 2$.
There remains a distinction between the maps in \eqref{cov}
and the symbols in Theorem~\ref{main}: the inverse map $g$
may have unbounded image, whereas each operator symbol maps
$\D$ into $\D$. The converse implication in
Theorem~\ref{main} uses the integral-means characterization
to pass between these classes.

Consider the Koebe function
\[
 k(z)=\frac{z}{(1-z)^2},
 \qquad
 k'(z)=\frac{1+z}{(1-z)^3}.
\]
It maps $\D$ conformally onto
$\Omega_k=\C\setminus(-\infty,-1/4]$, see \cite{Duren}.
For $\psi_k=k^{-1}$ and $t=2-p$, formula \eqref{cov} gives
\[
 \int_{\Omega_k}|\psi_k'(w)|^p\,dA(w)
 =\int_\D |1+z|^t |1-z|^{-3t}\,dA(z).
\]
The two factors can be examined separately near $-1$ and $1$.

Fix $0<\eta<1/2$ and write
$U_\zeta=\{z\in\D:|z-\zeta|<\eta\}$ for $\zeta\in\T$.
In polar coordinates $z=\zeta(1+\rho e^{i\theta})$, the
condition $z\in\D$ is equivalent to
\[
 |1+\rho e^{i\theta}|^2<1
 \quad\Longleftrightarrow\quad
 \cos\theta<-\frac{\rho}{2}.
\]
For $0<\rho<\eta$, the allowed angles have total length
$2\arccos(\rho/2)$, which is bounded above and below by
positive constants. Hence, for every real $\alpha$,
\[
 \int_{U_\zeta}|z-\zeta|^\alpha\,dA(z)
 =\frac{1}{\pi}\int_0^\eta
      2\arccos(\rho/2)\,\rho^{\alpha+1}\,d\rho
 <\infty
 \quad\Longleftrightarrow\quad
 \alpha>-2.
\]
At $\alpha=-2$, the integral diverges logarithmically.

On $U_{-1}$ the quantity $|1-z|$ is bounded above and away
from zero. For fixed $t$, the integrand is therefore comparable
to $|z+1|^t$, and the local integral is finite exactly when
$t>-2$. On $U_1$ the factor $|1+z|$ is bounded above and away
from zero, so the corresponding condition is $-3t>-2$, or
$t<2/3$. On the remainder of $\D$, both factors are bounded
above and away from zero. Thus
\[
 \int_{\Omega_k}|\psi_k'(w)|^p\,dA(w)<\infty
 \quad\Longleftrightarrow\quad
 -2<2-p<\frac23
 \quad\Longleftrightarrow\quad
 \frac43<p<4.
\]

At $p=4$, the logarithmic divergence comes from the simple
zero of $k'$ at $-1$. At $p=4/3$, it comes from the pole of
order three at $1$. Thus one conformal map accounts for both
endpoints and shows that the exponent interval in
Theorem~\ref{main}\textup{(i)} is sharp. Its upper endpoint
is the one detected by the negative powers of the derivative
in Shimorin's operator formulation.

\section{The pullback measure and the square criterion}

Let $\alpha>-1$. We write $A^2_\alpha$ for the space of
holomorphic functions on $\D$ with finite squared norm
\[
   \|f\|_{A^2_\alpha}^2
   =\int_\D |f(z)|^2(1-|z|^2)^\alpha\,dA(z),
   \qquad dA(z)=\frac{dx\,dy}{\pi}.
\]
In particular, $A^2_0=A^2(\D)$. For an arc $I\subset\T$ of
normalized length $h=|I|$, $0<h\leq1$, let
\[
   S(I)=\{r\zeta:\zeta\in I,\ 1-h\leq r<1\}.
\]
We include $I=\T$, for which $S(\T)=\D$.
For the corresponding Carleson sectors defined using unnormalized
arc length, see \cite{Girela}.
Since $I$ has angular
length $2\pi h$, polar integration gives
\begin{align*}
   \int_{S(I)}(1-|z|^2)^\alpha\,dA(z)
   &=2h\int_{1-h}^{1}r(1-r^2)^\alpha\,dr\\
   &=\frac{h}{\alpha+1}
       \bigl[1-(1-h)^2\bigr]^{\alpha+1}\\
   &=\frac{(2-h)^{\alpha+1}}{\alpha+1}\,h^{\alpha+2}.
\end{align*}
Thus the weighted area of $S(I)$ is comparable to
$h^{\alpha+2}$, uniformly in $I$, with constants depending
only on $\alpha$.

The Bergman Carleson embedding theorem \cite{Hastings,DS}
states that, for a positive Borel measure $\nu$ on $\D$,
\[
   \int_\D |f|^2\,d\nu
   \leq M\|f\|_{A^2_\alpha}^2
   \qquad(f\in A^2_\alpha)
\]
holds for some finite $M$ if and only if
\[
   L_\alpha(\nu)
   =\sup_{\substack{I\subset\T\\0<|I|\leq1}}
        \frac{\nu(S(I))}{|I|^{\alpha+2}}<\infty.
\]
The least admissible $M$ is comparable to $L_\alpha(\nu)$,
with constants depending only on $\alpha$.

Fix a univalent holomorphic self-map $\ph$ of $\D$ and let
$c\in\mathbb R$. For a Borel set $U\subset\D$, define
\[
   \mu_c(U)
   =\int_{\ph^{-1}(U)}|\ph'(z)|^{2c}\,dA(z).
\]
Thus $\mu_c$ is the pushforward under $\ph$ of the measure
$|\ph'|^{2c}\,dA$ on the source disk. In particular, for every
nonnegative Borel function $F$,
\[
   \int_\D F(w)\,d\mu_c(w)
   =\int_\D F(\ph(z))|\ph'(z)|^{2c}\,dA(z).
\]
Indeed, this identity is the definition of $\mu_c$ when $F$
is an indicator function. Linearity gives it for nonnegative
simple functions, and monotone convergence gives the general
case. Taking $F=|f|^2$ yields
\[
   \int_\D |f(w)|^2\,d\mu_c(w)
   =\int_\D |f(\ph(z))|^2|\ph'(z)|^{2c}\,dA(z).
\]
This equality holds in $[0,\infty]$ before boundedness of
$W_{\ph,c}$ has been established.

For later use, put $E_I=\ph^{-1}(S(I))$ and define
\[
   \K_\ph(c)
   =\sup_{\substack{I\subset\T\\0<|I|\leq1}}
      \frac{1}{|I|^2}\int_{E_I}|\ph'(z)|^{2c}\,dA(z).
\]
The preceding identity shows that the least embedding constant
for $\mu_c$ is precisely $\|W_{\ph,c}\|^2$ whenever the
operator is bounded. Applying the embedding theorem with
$\alpha=0$ gives (see also \cite{GGKP})
\begin{equation}\label{KC}
   W_{\ph,c}\in\mathcal B(A^2(\D))
   \quad\Longleftrightarrow\quad
   \K_\ph(c)<\infty,
   \qquad
   \|W_{\ph,c}\|^2\asymp\K_\ph(c)
   \quad\text{in the bounded case}.
\end{equation}
The comparison constants are independent of $\ph$ and $c$.
The choice $I=\T$ tests the total mass of $\mu_c$. The smaller
arcs test whether a square of side length $h$ can carry more
than a constant multiple of $h^2$ of this mass.

Univalence also gives a density formula on the image domain.
Let $G=\ph(\D)$ and let $\tau:G\to\D$ be the inverse of $\ph$.
Since $\ph'(\tau(w))=1/\tau'(w)$ and the Jacobian of $\tau$
is $|\tau'(w)|^2$, a change of variables gives
\[
   \mu_c(U)
   =\int_{U\cap G}|\ph'(\tau(w))|^{2c}|\tau'(w)|^2\,dA(w)
   =\int_{U\cap G}|\tau'(w)|^{2-2c}\,dA(w).
\]
For $U=S(I)$, this identifies the numerator in $\K_\ph(c)$
as an integral over $S(I)\cap G$. Its denominator remains
$|I|^2$, the area scale of the full square. In particular,
\[
   \K_\ph(c)<\infty
   \quad\Longleftrightarrow\quad
   \int_{S(I)\cap G}|\tau'(w)|^{2-2c}\,dA(w)
      \leq C_{\ph,c}|I|^2
   \quad\text{for every }I.
\]
When $-1<c<0$, the exponent $2-2c$ lies in $(2,4)$.
This is the local inverse-derivative estimate that connects
the square criterion with Brennan's integrability problem.
\subsection{Proof of the unweighted square criterion}

We give the proof in the normalization used in \eqref{KC}.
For a positive Borel measure $\mu$ on $\D$, write
\[
   L=\sup_I\frac{\mu(S(I))}{|I|^2},
   \qquad
   M=\sup_{\|f\|_2=1}\int_\D |f|^2\,d\mu.
\]
We prove both estimates in $L\asymp M$.

Suppose $M<\infty$. Fix an arc $I$ of normalized length $h$,
let $\xi$ be its midpoint, and put $\lambda=(1-h)\xi$.
For $I=\T$, take any $\xi\in\T$, so that $\lambda=0$.
The normalized Bergman kernel at $\lambda$ is
\[
   k_\lambda(w)
   =\frac{1-|\lambda|^2}{(1-\overline{\lambda}w)^2},
   \qquad \|k_\lambda\|_2=1.
\]
If $w=r\zeta\in S(I)$, write $\zeta=\xi e^{i\theta}$ with
$|\theta|\leq\pi h$. Since $1-r\leq h$,
\begin{align*}
   |1-\overline{\lambda}w|
   &\leq 1-(1-h)r+(1-h)r\,|1-e^{i\theta}|\\
   &\leq (1-r)+hr+|\theta|
    \leq (2+\pi)h.
\end{align*}
Also $1-|\lambda|^2=2h-h^2\geq h$. It follows that
\[
   |k_\lambda(w)|^2\geq \frac{1}{(2+\pi)^4h^2}
   \qquad(w\in S(I)).
\]
Integration over the square now gives
\[
   \frac{\mu(S(I))}{(2+\pi)^4h^2}
   \leq\int_\D |k_\lambda|^2\,d\mu
   \leq M.
\]
Taking the supremum over $I$ proves $L\leq(2+\pi)^4M$.

Conversely, suppose $L<\infty$. For each $j\geq0$, divide $\T$ into
$2^j$ half-open dyadic arcs of normalized length $h=2^{-j}$.
Associate to each such arc $I$ the tile
\[
   Q(I)=\{r\zeta:\zeta\in I,\ h/2<1-r\leq h\}.
\]
At level $j=0$ the unique tile contains the origin. With the
indicated endpoint conventions the tiles form a Borel partition
of $\D$. Since $Q(I)\subset S(I)$,
\[
   \mu(Q(I))\leq Lh^2.
\]

Write $Q=Q(I)$ and put
$Q^*=\bigcup_{z\in Q}D(z,h/8)$, where $D(z,s)$ denotes the
Euclidean disk of radius $s$. For $z\in Q$ we have
$1-|z|>h/2$, so $D(z,h/8)\subset\D$. The submean inequality
for $|f|^2$, applied with normalized area measure, gives
\[
   |f(z)|^2
   \leq \frac{64}{h^2}\int_{D(z,h/8)}|f(w)|^2\,dA(w)
   \leq \frac{64}{h^2}\int_{Q^*}|f(w)|^2\,dA(w).
\]
Consequently,
\[
   \int_Q |f|^2\,d\mu
   \leq \mu(Q)\sup_Q |f|^2
   \leq 64L\int_{Q^*}|f|^2\,dA.
\]

It remains to bound the number of enlarged tiles containing
a given point $w$. If $w\in Q^*$, there is a $z\in Q$ with
$|w-z|<h/8$. Hence
\[
   \frac{3h}{8}<1-|w|<\frac{9h}{8}.
\]
For fixed $w$, the possible values of $h$ therefore lie in an
interval whose endpoint ratio is $3$. This permits at most two
dyadic scales. At any such scale with $h\leq1/2$, we have
$|z|\geq1/2$ and $w\ne0$, so
\[
   \left|\frac{w}{|w|}-\frac{z}{|z|}\right|
   \leq \frac{2|w-z|}{|z|}
   \leq 4|w-z|<\frac h2.
\]
Thus $I$ meets an arc centered at $w/|w|$ of angular length
at most a fixed multiple of $h$. Only a bounded number of
dyadic arcs of length $h$ can meet that arc. The scale $h=1$
contributes a single tile. This proves that
$\sum_Q\mathbf 1_{Q^*}\leq N$ on $\D$ for an absolute
constant $N$.

Summing over the tiles gives
\[
   \int_\D |f|^2\,d\mu
   \leq 64L\sum_Q\int_{Q^*}|f|^2\,dA
   \leq 64NL\|f\|_2^2.
\]
Therefore $M\leq64NL$, completing the proof.
\section{A countable family of tests}

Recall that $E_I=\ph^{-1}(S(I))$ and that
\[
   \K_\ph(c)
   =\sup_I\frac{1}{|I|^2}
      \int_{E_I}|\ph'(z)|^{2c}\,dA(z).
\]
By \eqref{KC}, boundedness of $W_{\ph,c}$ on $A^2(\D)$ is
equivalent to finiteness of $\K_\ph(c)$. The following
theorem shows that the entire interval $-1<c<0$ can be tested
along a single sequence chosen independently of the symbol.

\begin{theorem}\label{sequence}
Fix a sequence $(b_n)_{n\geq2}$ in $(-1,0)$ such that
$b_n\downarrow-1$. For each univalent holomorphic self-map
$\ph$ of $\D$, the following assertions are equivalent.
\begin{enumerate}[label=\textup{(\roman*)}]
\item $W_{\ph,b}$ is bounded on $A^2(\D)$ for every $-1<b<0$.
\item For every $n\geq2$, there is a finite constant
      $C_{\ph,n}$ such that
      \[
         \int_{E_I}|\ph'(z)|^{2b_n}\,dA(z)
         \leq C_{\ph,n}|I|^2
         \qquad\text{for every arc }I\subset\T.
      \]
\end{enumerate}
The constant in \textup{(ii)} may depend on both $\ph$ and $n$.
\end{theorem}

\begin{proof}
If \textup{(i)} holds, then \eqref{KC} gives
$\K_\ph(b_n)<\infty$ for every $n$. Thus \textup{(ii)}
holds with $C_{\ph,n}=\K_\ph(b_n)$.

For the converse, we first record the interpolation inequality.
Suppose $u,v\in\mathbb R$ satisfy
$\K_\ph(u),\allowbreak\K_\ph(v)<\infty$. Fix $0<\theta<1$ and put
$c=\theta u+(1-\theta)v$. For each arc $I$, H\"older's
inequality with conjugate exponents $1/\theta$ and
$1/(1-\theta)$ gives
\begin{align*}
   \int_{E_I}|\ph'|^{2c}\,dA
   &=\int_{E_I}
       \bigl(|\ph'|^{2u}\bigr)^\theta
       \bigl(|\ph'|^{2v}\bigr)^{1-\theta}\,dA\\
   &\leq
       \left(\int_{E_I}|\ph'|^{2u}\,dA\right)^\theta
       \left(\int_{E_I}|\ph'|^{2v}\,dA\right)^{1-\theta}\\
   &\leq
       \K_\ph(u)^\theta\K_\ph(v)^{1-\theta}|I|^2.
\end{align*}
The power of $|I|$ in the last line is
$2\theta+2(1-\theta)=2$. Dividing by $|I|^2$ and taking the
supremum over $I$ proves
\begin{equation}\label{eq:square-log-convexity}
   \K_\ph\bigl(\theta u+(1-\theta)v\bigr)
   \leq \K_\ph(u)^\theta\K_\ph(v)^{1-\theta}.
\end{equation}

Now assume \textup{(ii)} and fix $b\in(-1,0)$. Since
$b_n\downarrow-1$, we can choose $n$ such that $b_n<b<0$.
At exponent zero, $W_{\ph,0}=C_\ph$ is the ordinary
composition operator. It is bounded on $A^2(\D)$
\cite{Cowen}, so \eqref{KC} gives $\K_\ph(0)<\infty$.
Set $\theta=b/b_n$. Then $0<\theta<1$ and
$b=\theta b_n+(1-\theta)0$. Applying
\eqref{eq:square-log-convexity} with $u=b_n$ and $v=0$ gives
\[
   \K_\ph(b)
   \leq \K_\ph(b_n)^\theta\K_\ph(0)^{1-\theta}
   \leq C_{\ph,n}^{\theta}\K_\ph(0)^{1-\theta}
   <\infty.
\]
A final application of \eqref{KC} proves that $W_{\ph,b}$ is
bounded. Since $b$ was arbitrary, \textup{(i)} follows.
\end{proof}

\begin{corollary}
\label{seqcor}
Brennan's assertion is equivalent to the following condition.
For every univalent holomorphic self-map $\ph$ of $\D$ and
every integer $n\geq2$, there exists $C_{\ph,n}<\infty$
such that
\begin{equation}\label{tests}
   \int_{E_I}|\ph'(z)|^{-2+2/n}\,dA(z)
   \leq C_{\ph,n}|I|^2
   \qquad\text{for every arc }I\subset\T.
\end{equation}
\end{corollary}

\begin{proof}
Choose $b_n=-1+1/n$ in Theorem~\ref{sequence}. Since
$2b_n=-2+2/n$, condition \eqref{tests} is equivalent, for
each fixed $\ph$, to boundedness of $W_{\ph,b}$ for every
$-1<b<0$. Requiring this for every univalent self-map gives
the operator condition in Shimorin's characterization,
Theorem~\ref{main}.
\end{proof}

For a concrete choice of index, take $b=-3/4$. The inequality
$b_n<b$ holds whenever $n>1/(1+b)=4$. With $n=5$ we have
$b_5=-4/5$ and
\[
   \theta=\frac{-3/4}{-4/5}=\frac{15}{16}.
\]
Consequently,
\[
   \K_\ph(-3/4)
   \leq \K_\ph(-4/5)^{15/16}\K_\ph(0)^{1/16}.
\]
The index is chosen from $b$ alone, before the supremum over
arcs is taken. Hence the argument requires a bound uniform in
$I$ for each selected exponent. The growth of these bounds
as $n\to\infty$ is a separate endpoint question.

\section{Conformal estimates in the forward implication}

We prove that Brennan's area-integrability assertion implies
the boundedness of $W_{\ph,b}$ on $A^2(\D)$ for every univalent
holomorphic self-map $\ph$ and every $-1<b<0$. The proof uses
one uniform integral-means estimate. We first state that estimate
and then show how to localize it on the preimage of each
Carleson square.

For a univalent function $g$ on $\D$ and $t\in\mathbb R$, put
\[
   M_g(r,t)=\int_\T |g'(r\zeta)|^t\,dm(\zeta),
   \qquad
   \beta_g(t)=\limsup_{r\uparrow1}
      \frac{\log M_g(r,t)}{\log(1/(1-r))}.
\]
Let $B(t)=\sup_g\beta_g(t)$, where the supremum is taken over
all univalent functions on $\D$, and let $B_{\rm bd}(t)$ denote
the corresponding supremum over bounded univalent functions.
Replacing $g$ by $Ag+B_0$, with $A\ne0$, multiplies
$M_g(r,t)$ by $|A|^t$ and leaves $\beta_g(t)$ unchanged.
Thus one may impose the normalization $g(0)=0$, $g'(0)=1$
when taking either supremum.

For negative $t$, the bounded and unrestricted spectra agree
\cite{Bert}. In particular, the spectral characterization of
Brennan's assertion is
\[
   B_{\rm bd}(-2)=B(-2)=1.
\]
This is the critical value associated with the negative linear
branch of the universal spectrum \cite{CM,Bert}. We use the
following quantitative consequence of this equality. By
\cite[Theorem~3.7, parts \textup{(a)} and \textup{(f)}]{Bert},
there is an absolute constant $C_B$ such that every normalized
univalent function $F$ satisfies
\begin{equation}\label{eq:bertilsson-critical}
   \int_\T |F'(r\zeta)|^{-2}\,dm(\zeta)
   \leq \frac{C_B}{1-r},
   \qquad 0<r<1.
\end{equation}
Here $dm$ is normalized arc measure. The constant is independent
of both $F$ and $r$. This uniformity allows us to choose $F$
separately for each square.


Fix a univalent holomorphic self-map $\ph$ and a real exponent
$-1<b<0$. Set $a=\ph(0)$ and let
\[
   m_a(w)=\frac{a-w}{1-\overline a w},
   \qquad \widetilde\ph=m_a\circ\ph.
\]
Then $\widetilde\ph(0)=0$. We first explain why it suffices to
prove boundedness for $\widetilde\ph$. Since
\[
   |m_a'(w)|=\frac{1-|a|^2}{|1-\overline a w|^2},
\]
the derivative is bounded above and bounded away from zero on
$\D$ for fixed $a$. Changing variables $u=m_a(w)$ gives
\[
   \|W_{m_a,b}f\|_2^2
   =\int_\D |f(u)|^2
      |m_a'(m_a^{-1}(u))|^{2b-2}\,dA(u).
\]
The density is bounded above and below by positive constants.
Moreover, $m_a^{-1}=m_a$, and the chain rule gives a bounded
inverse for $W_{m_a,b}$ after a compatible choice of logarithms.
With the same convention,
\[
   W_{\widetilde\ph,b}=W_{\ph,b}W_{m_a,b},
   \qquad
   W_{\ph,b}=W_{\widetilde\ph,b}W_{m_a,b}^{-1}.
\]
Other branch choices introduce only a unimodular scalar.
We may therefore assume henceforth that $\ph(0)=0$.
Schwarz's lemma then gives $|\ph(z)|\leq |z|$ on $\D$.


Fix $\lambda\in\D$ and define
\[
   P_\lambda(w)=w-\frac{\overline\lambda}{2}w^2.
\]
For $u,v\in\D$,
\[
   P_\lambda(u)-P_\lambda(v)
   =(u-v)\left(1-\frac{\overline\lambda}{2}(u+v)\right).
\]
The second factor is nonzero because
$|\overline\lambda(u+v)/2|<1$. Thus $P_\lambda$ is univalent
on $\D$. Since $\ph(0)=0$ and $\ph'(0)\ne0$, the function
\[
   F_\lambda(z)=\frac{P_\lambda(\ph(z))}{\ph'(0)}
\]
is univalent and satisfies $F_\lambda(0)=0$ and
$F_\lambda'(0)=1$. Its derivative is
\[
   F_\lambda'(z)
   =\frac{\ph'(z)(1-\overline\lambda\ph(z))}{\ph'(0)}.
\]
Applying \eqref{eq:bertilsson-critical} to $F_\lambda$ yields
\begin{equation}\label{circle}
   \int_\T
      \frac{|\ph'(r\zeta)|^{-2}}
           {|1-\overline\lambda\ph(r\zeta)|^2}\,dm(\zeta)
   \leq \frac{C_B}{|\ph'(0)|^2(1-r)},
   \qquad 0<r<1.
\end{equation}
The right-hand side is independent of $\lambda$.

Let $I\subset\T$ have normalized length $h\in(0,1]$ and
midpoint $\xi$. For $I=\T$, choose any $\xi\in\T$. Put
\[
   E_I=\ph^{-1}(S(I)),\qquad
   \lambda=(1-h)\xi,\qquad v(z)=1-|z|^2.
\]
If $w=s\eta\in S(I)$, then $1-s\leq h$ and
$|1-\overline\xi\eta|\leq\pi h$. Consequently,
\[
   |1-\overline\lambda w|
   \leq 1-(1-h)s+(1-h)s|1-\overline\xi\eta|
   \leq (2+\pi)h.
\]
Also, if $z\in E_I$, then
\[
   |z|\geq|\ph(z)|\geq1-h.
\]
These two inequalities localize the circular estimate in the
target disk and restrict the radial integration in the source
disk.

For $0<r<1$, put
$A_r=\{\zeta\in\T:r\zeta\in E_I\}$. The preceding bound on
$|1-\overline\lambda\ph|$ and \eqref{circle} give
\[
   \int_{A_r}|\ph'(r\zeta)|^{-2}\,dm(\zeta)
   \leq (2+\pi)^2h^2
      \int_\T\frac{|\ph'(r\zeta)|^{-2}}
                   {|1-\overline\lambda\ph(r\zeta)|^2}
                   \,dm(\zeta)
   \leq \frac{D_\ph h^2}{1-r},
\]
where $D_\ph=(2+\pi)^2C_B/|\ph'(0)|^2$.
For any $a>0$, use $dA=2r\,dr\,dm$ and
$1-r^2\leq2(1-r)$ to obtain
\begin{align}
   \int_{E_I}|\ph'(z)|^{-2}v(z)^a\,dA(z)
   &\leq 2^{a+1}D_\ph h^2
          \int_{1-h}^1(1-r)^{a-1}\,dr \notag\\
   &=\frac{2^{a+1}D_\ph}{a}\,h^{2+a}.
   \label{s1}
\end{align}
The assumption $a>0$ is essential in this integration: at
$a=0$ the radial majorant has a logarithmic divergence.

We need only the weight $v^{-1/2}$. Since $\ph(0)=0$,
Littlewood's subordination principle \cite{Cowen} gives
\[
   \int_\T |f(\ph(r\zeta))|^2\,dm(\zeta)
   \leq \int_\T |f(r\zeta)|^2\,dm(\zeta),
   \qquad 0<r<1.
\]
Integrating against $2r(1-r^2)^{-1/2}\,dr$ shows that
composition by $\ph$ is a contraction on $A^2_{-1/2}$.
Equivalently, the measure
\[
   \nu(U)=\int_{\ph^{-1}(U)}v(z)^{-1/2}\,dA(z)
\]
satisfies
$\int_\D|f|^2\,d\nu\leq\|f\|_{A^2_{-1/2}}^2$.
The weighted square criterion \cite{DS}, applied with
$\alpha=-1/2$, therefore gives
\begin{equation}\label{s0}
   \int_{E_I}v(z)^{-1/2}\,dA(z)
   \leq C_0 h^{3/2}.
\end{equation}
The constant $C_0$ is independent of $I$.

Write $s=-b$, so that $0<s<1$, and choose
\[
   a=\frac{1-s}{2s}>0.
\]
Then $sa=(1-s)/2$, and the integrand factors exactly as
\[
   |\ph'(z)|^{2b}
   =\bigl(|\ph'(z)|^{-2}v(z)^a\bigr)^s
      \bigl(v(z)^{-1/2}\bigr)^{1-s}.
\]
Applying H\"older's inequality on $E_I$ with exponents
$1/s$ and $1/(1-s)$, followed by \eqref{s1} and \eqref{s0},
we obtain
\begin{align*}
   \mu_b(S(I))
   &=\int_{E_I}|\ph'|^{2b}\,dA\\
   &\leq
      \left(\int_{E_I}|\ph'|^{-2}v^a\,dA\right)^s
      \left(\int_{E_I}v^{-1/2}\,dA\right)^{1-s}\\
   &\leq
      \left(\frac{2^{a+1}D_\ph}{a}\right)^s
      C_0^{\,1-s}\,
      h^{s(2+a)+(1-s)3/2}.
\end{align*}
The exponent of $h$ is
\[
   s(2+a)+(1-s)\frac32
   =2+sa-\frac{1-s}{2}=2.
\]
Hence $\mu_b(S(I))\leq C_{\ph,b}|I|^2$ for every arc $I$.
Taking the supremum over $I$ gives $\K_\ph(b)<\infty$, and
\eqref{KC} yields boundedness of $W_{\ph,b}$ on $A^2(\D)$.
The automorphism reduction transfers the conclusion to the
original symbol. This proves the forward implication of
Theorem~\ref{main}.
\section{The converse and the endpoint}

Assume that \eqref{ineq} holds for every univalent holomorphic
self-map $\ph$ of $\D$ and every $-1<b<0$. We show that this
assumption forces the spectral identity $B_{\rm bd}(-2)=1$.


Fix $t\in(-2,0)$ and set $b=t/2$. Since $\|1\|_2=1$,
substitution of $f\equiv1$ into \eqref{ineq} gives
\[
   \int_\D |\ph'(z)|^t\,dA(z)
   =\|W_{\ph,b}1\|_2^2
   \leq C_{\ph,b}<\infty.
\]
Let $g$ be any bounded univalent function on $\D$. Choose
$\rho>0$ such that $\rho\|g\|_\infty<1$. Then $\ph=\rho g$
is a univalent self-map of $\D$, and hence
\[
   A_g(t)=\int_\D |g'(z)|^t\,dA(z)
   =\rho^{-t}\int_\D |(\rho g)'(z)|^t\,dA(z)<\infty.
\]
$A_g(t)$ may depend on both $g$ and $t$.

Since $g'$ has no zeros in $\D$, it has a holomorphic logarithm.
Thus $|g'|^t$ is the squared modulus of the holomorphic function
$(g')^{t/2}$ and is subharmonic. Its circular mean $M_g(r,t)$
is therefore nondecreasing in $r$. For $0<r<1$, this gives
\begin{align*}
   (1-r^2)M_g(r,t)
   &=\int_r^1 M_g(r,t)\,2s\,ds\\
   &\leq\int_r^1 M_g(s,t)\,2s\,ds
    \leq A_g(t).
\end{align*}
Consequently,
\[
   \frac{\log M_g(r,t)}{\log(1/(1-r))}
   \leq 1+
   \frac{\log A_g(t)-\log(1+r)}{\log(1/(1-r))}.
\]
For fixed $g$ and $t$, the last fraction tends to zero as
$r\uparrow1$. It follows that $\beta_g(t)\leq1$. Taking the
supremum over bounded univalent $g$ now yields
\[
   B_{\rm bd}(t)\leq1,\qquad -2<t<0.
\]
The bounded universal spectrum is finite and convex in a
neighborhood of $-2$, and hence continuous there
\cite{Bert,CM}. Letting $t\downarrow-2$, we obtain
\begin{equation}\label{eq:converse-upper}
   B_{\rm bd}(-2)\leq1.
\end{equation}


Consider
\[
   g_*(z)=\frac{(1-z)^2}{4}.
\]
Since $|1-z|<2$ on $\D$, we have $g_*(\D)\subset\D$.
Moreover, $1-z$ lies in the open right half-plane, on which
the squaring map is injective. Thus $g_*$ is a univalent
disk self-map. Its derivative is $g_*'(z)=-(1-z)/2$. For
$0<r<1$, the geometric series and Parseval's identity give
\begin{align*}
   M_{g_*}(r,-2)
   &=4\int_\T \frac{dm(\zeta)}{|1-r\zeta|^2}\\
   &=4\int_\T
       \left|\sum_{n=0}^{\infty}r^n\zeta^n\right|^2dm(\zeta)
     =4\sum_{n=0}^{\infty}r^{2n}
     =\frac{4}{1-r^2}.
\end{align*}
In particular,
\[
   \beta_{g_*}(-2)
   =\lim_{r\uparrow1}
      \frac{\log(4/(1-r^2))}{\log(1/(1-r))}
   =1.
\]
This gives $B_{\rm bd}(-2)\geq1$. Together with
\eqref{eq:converse-upper}, it proves $B_{\rm bd}(-2)=1$.
The spectral characterization recalled in the preceding
section now gives Brennan's area-integrability assertion.
This completes the converse implication in Theorem~\ref{main}.

The same calculation identifies precisely what fails at
$b=-1$. For $0<R<1$,
\[
   \int_{|z|<R}|W_{g_*,-1}1(z)|^2\,dA(z)
   =\int_0^R \frac{8r}{1-r^2}\,dr
   =4\log\frac{1}{1-R^2}.
\]
The right-hand side tends to infinity as $R\uparrow1$.
Thus $W_{g_*,-1}1\notin A^2(\D)$, and the universal
boundedness assertion cannot include $b=-1$.

\begin{corollary}
For every univalent holomorphic self-map $\ph$ of $\D$ and
every $-1<b<0$, the operator $W_{\ph,b}$ is bounded on
$A^2(\D)$.
\end{corollary}

\begin{proof}
Binder, Ivrii, Prause and Smirnov \cite[Theorem~1.1]{BIPS}
prove that
\[
   B_{\rm bd}(t)\leq\frac{t^2}{4},
   \qquad -2\leq t\leq2.
\]
At $t=-2$ this gives $B_{\rm bd}(-2)\leq1$, while the
explicit map $g_*$ above gives the reverse inequality.
Hence $B_{\rm bd}(-2)=1$ unconditionally. Applying the
forward implication of Theorem~\ref{main} proves the result.
\end{proof}

\section{Endpoint behavior for analytic symbols}
The countable test leaves its constants free to depend on $n$. We now compute the leading norm for a class in which this dependence has a geometric description. Use the inner product linear in the first variable and the Bergman kernel $K_w(z)=(1-\bar w z)^{-2}$. Write $P_w f=f(w)K_w$; then $\langle P_w f,f\rangle=|f(w)|^2$ and $\|P_w\|=(1-|w|^2)^{-2}$.

\begin{theorem}\label{limit}
Let $\ph$ be a univalent holomorphic self-map extending holomorphically to a neighborhood of $\overline\D$. Assume its derivative vanishes on $\T$ precisely at the distinct points $\zeta_1,\ldots,\zeta_m$, each zero is simple, and $w_j=\ph(\zeta_j)\in\D$. For $0<\delta<1$, set $T_\delta=W_{\ph,-1+\delta}$. Then $T_\delta$ is bounded and
\begin{equation}\label{ranklim}
 \delta T_\delta^*T_\delta\longrightarrow
 L_\ph =\sum_{j=1}^m \frac{P_{w_j}}{2|\ph''(\zeta_j)|^2}
 \quad\text{in operator norm as }\delta\downarrow0 .
\end{equation}
In particular $\delta\|T_\delta\|^2=\|L_\ph\|+O_\ph(\delta)$. If $m\ge1$, the leading constant is strictly positive.
\end{theorem}
\begin{proof}
Choose disjoint caps $U_j=\D\cap D(\zeta_j,\eta)$ so small that their images have compact closure in $\D$. With $c_j=\ph''(\zeta_j)\ne0$, factor
$\ph'(z)=c_j(z-\zeta_j)H_j(z)$, where $H_j(\zeta_j)=1$ and $H_j$ is zero-free on the closed cap. On a circle of radius $\rho$ about $\zeta_j$ the angular width inside $\D$ is $2\arccos(\rho/2)=\pi+O(\rho)$. This follows by rotating $\zeta_j$ to $1$ and solving $|1+\rho e^{it}|<1$. In particular
\[
 \frac{\delta}{\pi}\int_0^\eta \rho^{-1+2\delta}
       2\arccos(\rho/2)\,d\rho
 =\frac{\eta^{2\delta}}2+O(\delta)\longrightarrow\frac12.
\]
The factor $1/2$ reflects both normalized area and the half-plane angle.\\
On $U_j$, $|H_j(z)|^{-2+2\delta}=1+O(|z-\zeta_j|)$ uniformly for $0<\delta<1/2$, by smoothness near $1$. The error has uniformly bounded integral against $\rho^{-1+2\delta}d\rho$. The scalar calculation therefore gives
\begin{equation}\label{mass}
 \delta\int_{U_j}|\ph'|^{-2+2\delta}\dd A
 =\frac{(|c_j|\eta)^{2\delta}}{2|c_j|^2}+O_\ph(\delta)
 =\frac1{2|c_j|^2}+O_\ph(\delta).
\end{equation}
Here $(|c_j|\eta)^{2\delta}=\exp(2\delta\log(|c_j|\eta))=1+O_\ph(\delta)$.
All masses are finite for each $\delta>0$. Outside the union of the caps, compactness of the closed remainder gives $0<d\le|\ph'|\le D<\infty$. Thus the contribution there to $\|T_\delta f\|^2$ is bounded by $C\|C_\ph f\|^2\lesssim\|f\|^2$, uniformly for $0<\delta<1$. On each cap the relative compactness of its image and boundedness of point evaluations control the integral by its finite mass times $C\|f\|^2$. This proves boundedness independently of the universal endpoint estimate.

For the norm limit take $\|f\|_2\le1$. On a closed disk strictly inside $\D$ containing the cap images and the $w_j$, both $|f|$ and $|f'|$ are bounded uniformly in $f$ by the Bergman evaluation estimate and Cauchy's formula on a slightly larger disk. Since $\ph'(\zeta_j)=0$, Taylor's formula gives $|\ph(z)-w_j|\le C\rho^2$. Therefore
\[
 \big||f(\ph(z))|^2-|f(w_j)|^2\big|\le C\rho^2.
\]
After multiplication by $|\ph'|^{-2+2\delta}$ and integration, the error is at most $C\int_0^\eta\rho^{1+2\delta}\,d\rho=O(1)$. Combining this with the remainder estimate gives, uniformly on the unit ball,
\[
 \delta\|T_\delta f\|^2
 =\sum_j |f(w_j)|^2\,\delta\int_{U_j}|\ph'|^{-2+2\delta}\dd A
 +O(\delta).
\]
To see the uniformity explicitly, let
\[
 m_j(\delta)=\delta\int_{U_j}|\ph'(z)|^{-2+2\delta}\dd A(z),
 \qquad d_j=\frac1{2|c_j|^2}.
\]
The evaluation bound $|f(w_j)|^2\le (1-|w_j|^2)^{-2}\|f\|_2^2$ gives
\[
 \sup_{\|f\|_2\le1}
 \left|\delta\|T_\delta f\|_2^2-\langle L_\ph f,f\rangle\right|
 \le C\delta+\sum_{j=1}^m\frac{|m_j(\delta)-d_j|}{(1-|w_j|^2)^2}.
\]
Each summand is $O_\ph(\delta)$ by \eqref{mass}. The sum is finite and its upper bound is independent of $f$. For a bounded self-adjoint operator the norm equals the supremum of the absolute quadratic form over unit vectors. Applying this identity to the difference in \eqref{ranklim} and using the reverse triangle inequality gives
\[
 \big|\delta\|T_\delta\|^2-\|L_\ph\|\big|
 \le \|\delta T_\delta^*T_\delta-L_\ph\|=O_\ph(\delta).
\]
If $m\ge1$, then $\langle L_\ph 1,1\rangle=\sum_j d_j>0$. In particular, for $b_n=-1+1/n$, $\|W_{\ph,b_n}\|^2/n\to\|L_\ph\|$.  
\end{proof}

\section{Two critical points and the leading constant}

Theorem~\ref{limit} expresses the leading coefficient of
$\|W_{\ph,-1+\delta}\|^2$ as the norm of a finite-rank
operator. We first reduce its computation to a matrix of
Bergman kernel values and then evaluate that matrix for a
polynomial symbol with two boundary critical points.

Assume the hypotheses of Theorem~\ref{limit}, with $m\geq1$.
For $1\leq j\leq m$, put
\[
   w_j=\ph(\zeta_j),
   \qquad
   d_j=\frac{1}{2|\ph''(\zeta_j)|^2}.
\]
Define $V:A^2(\D)\to\C^m$ by
\[
   Vf=\bigl(\sqrt{d_1}f(w_1),\ldots,\sqrt{d_m}f(w_m)\bigr).
\]
Since $w_j\in\D$, each point evaluation is bounded. With the
inner products linear in the first variable, the reproducing
identity gives
\[
   V^*x=\sum_{j=1}^m\sqrt{d_j}\,x_jK_{w_j},
   \qquad x=(x_1,\ldots,x_m)\in\C^m.
\]
Consequently,
\[
   V^*Vf=\sum_{j=1}^m d_j f(w_j)K_{w_j}=L_\ph f.
\]
The matrix $G=VV^*$ has entries
\[
   G_{ij}
   =\sqrt{d_i d_j}\,K_{w_j}(w_i)
   =\frac{\sqrt{d_i d_j}}{(1-\overline{w_j}w_i)^2}.
\]
It is positive semidefinite, and
\[
   \|L_\ph\|=\|V^*V\|=\|V\|^2=\|VV^*\|
   =\lambda_{\max}(G).
\]
For one critical point this gives
$\|L_\ph\|=d_1(1-|w_1|^2)^{-2}$.

More generally, the rank of $L_\ph$ equals the number of
distinct values among $w_1,\ldots,w_m$. Indeed, evaluations at
distinct points are linearly independent by polynomial
interpolation, while repeated values give proportional
coordinates of $V$. Since $\ker(V^*V)=\ker V$, the ranks of
$L_\ph$ and $V$ agree.
\subsection{A polynomial with two boundary critical points}

Consider
\[
   \ph(z)=\frac12\left(z-\frac{z^3}{3}\right).
\]
For $z\in\D$,
\[
   |\ph(z)|
   \leq\frac12\left(|z|+\frac{|z|^3}{3}\right)
   <\frac23.
\]
Thus $\ph$ maps $\D$ into a relatively compact subset of
$\D$. To verify univalence, observe that
\[
   \Re\ph'(z)=\frac{1-\Re(z^2)}{2}
   \geq\frac{1-|z|^2}{2}>0.
\]
For distinct $u,v\in\D$, the segment joining them lies in
$\D$, and
\[
   \frac{\ph(u)-\ph(v)}{u-v}
   =\int_0^1\ph'\bigl(v+t(u-v)\bigr)\,dt.
\]
The integral has positive real part. Hence $\ph(u)\ne\ph(v)$.

Since $\ph'(z)=(1-z^2)/2$ and $\ph''(z)=-z$, the two boundary
critical points are simple. Their images and weights are
\[
   w_1=\ph(1)=\frac13,\qquad
   w_2=\ph(-1)=-\frac13,\qquad
   d_1=d_2=\frac12.
\]
The associated matrix is therefore
\[
   G=\frac12
     \begin{pmatrix}
       (1-1/9)^{-2} & (1+1/9)^{-2}\\
       (1+1/9)^{-2} & (1-1/9)^{-2}
     \end{pmatrix}
   =\frac12
     \begin{pmatrix}
       81/64  & 81/100\\
       81/100 & 81/64
     \end{pmatrix}.
\]
The vectors $(1,1)$ and $(1,-1)$ are eigenvectors, with
respective eigenvalues
\[
   \lambda_+
   =\frac12\left(\frac{81}{64}+\frac{81}{100}\right)
   =\frac{3321}{3200},
   \qquad
   \lambda_-
   =\frac12\left(\frac{81}{64}-\frac{81}{100}\right)
   =\frac{729}{3200}.
\]
Both are positive. The corresponding eigenfunctions of
$L_\ph=V^*V$ are proportional to
$K_{1/3}+K_{-1/3}$ and $K_{1/3}-K_{-1/3}$, respectively.
Thus the symmetric combination gives the leading constant.
Theorem~\ref{limit} yields
\[
   \|W_{\ph,-1+\delta}\|^2
   =\frac{3321}{3200\,\delta}+O(1)
   \qquad(\delta\downarrow0).
\]
In particular, along the sequence used in
Corollary~\ref{seqcor},
\[
   \|W_{\ph,-1+1/n}\|^2
   =\frac{3321}{3200}\,n+O(1)
   \qquad(n\to\infty).
\]

\section*{Declarations}

\noindent\textbf{Funding.}
The author declares that no funds, grants, or other support was received for the preparation of this manuscript.

\medskip
\noindent\textbf{Competing interests.}
The author declares that he has no competing interests.

\medskip
\noindent\textbf{Data availability.}
NA

\end{document}